\documentclass{amsart}
\usepackage{amssymb}
\usepackage{verbatim}
\usepackage{amsmath}
\usepackage{epsfig}
\usepackage{color}
\usepackage{graphics}
\usepackage[normalem]{ulem}
\usepackage{hyperref}
\usepackage{mathtools}
\usepackage{url}

\theoremstyle{plain}
\newtheorem{theo}{Theorem}[section]
\newtheorem{prop}[theo]{Proposition}
\newtheorem{coro}[theo]{Corollary}
\newtheorem{lemma}[theo]{Lemma}

\theoremstyle{definition}
\newtheorem{defi}[theo]{Definition}
\newtheorem{remark}[theo]{Remark}

\DeclareMathOperator\Ker{Ker}
\DeclareMathOperator\Supp{Supp}
\DeclareMathOperator\Rk{rk}
\DeclareMathOperator\rk{rk}
\DeclareMathOperator\Sub{Sub}
\DeclareMathOperator\PK{\mathcal{P}\mathcal{K}}
\DeclareMathOperator\Fix{Fix}
\newcommand\id{\mathrm{id}}
\newcommand\CB{\mathrm{\mathrm{CB}}}
\newcommand\Z{\mathbf{Z}}
\newcommand{\Subb}[2]{\mathrm{Sub}_{#2\le}(#1)}

\usepackage[dvipsnames]{xcolor}

\usepackage[draft,inline,nomargin,index]{fixme}

\fxsetup{theme=color,mode=multiuser}
\FXRegisterAuthor{ol}{aol}{\color{purple}OL}
\FXRegisterAuthor{dg}{adg}{\color{blue}DG}
\FXRegisterAuthor{yc}{ayc}{\color{ForestGreen}YC}

\input xy
\xyoption {all}

\title{On the Cantor--Bendixson rank of the space of subgroups of Thompson's group $F$}
\author[]{Yves Cornulier}
\address{Yves Cornulier, CNRS, Laboratoire de Mathématiques Jean Leray
2 rue de la Houssinière
BP 92208
F-44322 Nantes Cedex 3}
\email{ycornulier@univ-nantes.fr}

\author[]{Damien Gaboriau}
\address{Damien Gaboriau, CNRS, Unité de Mathématiques Pures et Appliquées, ENS de Lyon, 46, allée d'Italie, F-69364 Lyon cedex 7}
\email{damien.gaboriau@ens-lyon.fr}

\author[]{Olga Lukina}
\address{Olga Lukina, Mathematical Institute, Leiden University, P.O. Box 9512,
2300 RA Leiden,
The Netherlands}
\email{o.lukina@math.leidenuniv.nl }

\date{December 21, 2026} %

\thanks{This work started during the workshop ``{\it Branch groups: subgroups, rigidity, topologies}", at Univ. Complutense, Madrid, June 2026. We thank the organizers of the workshop, and acknowledge support of the Spanish Ministry of Science (grant code PID2024-155800NB-C31) and by the ERC (grant code SATURN, 101076148).\\
YC and DG are supported by the French CNRS and ANR Plage (ANR-24-CE40-3137). \\
OL is partially supported by the Dutch Research Council (NWO) under the grant OCENW.M.24.200 (grant ID \url{https://doi.org/10.61686/WMQWN26662}).}


\thanks{{\bf AI statement.} No AI was used in developing the proofs or typesetting this article.}

\begin{document}

\begin{abstract}
    We prove that the Cantor--Bendixson rank of the space of subgroups of Thompson's group $F$ is at least $\omega$, and that of its subspace of abelian subgroups is $\omega$.

\end{abstract}

\maketitle

\section{Introduction}

Thompson's group $F$ is the group of piecewise affine self-homeomorphisms of the interval $[0,1]$ which satisfy the following:
\begin{enumerate}
    \item The points where $f \in F$ is not differentiable are called \emph{breakpoints}. We assume that there is a finite number of breakpoints, and that the breakpoints are dyadic, i.e. they are contained in the set $D = [0,1] \cap \Z[\frac{1}{2}]$.
    \item  The slope of every affine piece is in $\{2^n:n \in \Z\}$.
\end{enumerate}

The group $F$ is finitely presented (see for instance \cite[Theorem 3.4]{CFP1996}). It has been the subject of extensive research and still holds many mysteries. In this article, we study the Cantor--Bendixson rank of the space of subgroups of $F$, and of the subspace of the abelian subgroups of $F$.

Given a countable discrete group $G$, let $\Sub(G)$ be the set of subgroups of $G$. It admits a natural compact Hausdorff topology, induced by inclusion into the power set $2^G$ endowed with the product topology, also called the Chabauty topology \cite{Chabauty-1950}. 
By the Cantor--Bendixson theorem, any Polish space $X$ admits a unique decomposition as a disjoint union of a closed subspace with no isolated point $\PK(X)$, called the \emph{perfect kernel}, and a countable complement. 
The Cantor--Bendixson rank of $X$, denoted by $\Rk_{\mathrm{CB}}(X)$, is the least ordinal $\alpha$ such that $X^{(\alpha)} = X^{(\alpha+1)} = \PK(X)$, where $X^{(\alpha)}$ are the Cantor-Bendixson derivatives of $X$, see Section \ref{subgroups-cb} for definitions and more details. For a group $G$ we denote $\PK(G)\coloneqq \PK(\Sub(G))$ and $\Rk_{\mathrm{CB}}(G)\coloneqq\Rk_{\mathrm{CB}}(\Sub(G))$.

Our main result is Theorem \ref{theo-11} below.
\begin{theo}\label{theo-11}
   The Cantor--Bendixson rank of Thompson's group $F$ is bounded below by the first limit ordinal, i.e. $\Rk_{\CB}(F) \geq \omega$.
More explicitly, for every $n$, there exists a finite subset $Y$ of $\Z[1/2]\cap (0,1)$ and a subgroup $H$ with $F'_Y\le H\le F_Y$ such that $H$ is in $\Sub(F)^{(n)} \setminus \Sub(F)^{(n+1)}$.
\end{theo}

See Proposition \ref{cbrank-fix} for a more precise result.

We are now interested in the perfect kernel $\PK(F)$, proving the following.

\begin{theo}\label{theo-12}
Every abelian subgroup of $F$ belongs to the perfect kernel $\PK(F)$. 
\end{theo}

Let $\mathcal A$ denote the closed subspace of abelian subgroups of $F$ with subspace topology from $\Sub(F)$. As we did for $\Sub(F)$, we can study the Cantor--Bendixson theory of this subspace as well.
\begin{theo}\label{theo-13} 
In the Cantor--Bendixson decomposition of $\mathcal A$ as
\[\mathcal A= \PK(\mathcal A) \sqcup \mathcal{B}\]
 the subspace  $\mathcal{B}$ is the set of abelian subgroups of $F$ with finitely many fixed 
points on $[0,1]$; it is infinite countable and dense in $\mathcal{A}$.
The Cantor--Bendixson rank of $\mathcal A$ is $\omega$.
\end{theo}

Theorems \ref{theo-11}, \ref{theo-12} and \ref{theo-13} are proved in Sections \ref{proof-theo11}, \ref{proof-theo12} and \ref{proof-theo13} respectively. In Section \ref{dynamics} we study the action of $F$ by conjugation on its space of subgroups, and prove that the orbit of every subgroup with infinitely many global fixed points, and of every abelian subgroup of $F$ accumulates at the trivial subgroup of $F$.

\section{Preliminaries}

\subsection{\texorpdfstring{Thompson's group $F$: basic properties}{Thompson's group F: basic properties}}

Since $F$  is a subgroup of $\operatorname{Homeo}^+([0,1])$, it is torsion-free.

\begin{defi}
    The \emph{fixed-point set} of $f \in F$ is the subset $\Fix(f)\coloneq\{x\in [0,1] : f(x)=x\}$.
    The \emph{support} of $f$ is the complement $\Supp(f)=[0,1] \smallsetminus \Fix(f).$
    
    The \emph{fixed-point set} of  a subgroup $H  \leq  F$ is the subset $\Fix(H)\coloneq \bigcap_{f\in H}\Fix(f)$ and its \emph{support} is the complement 
    $\Supp(H ) \coloneq [0,1] \smallsetminus \Fix(H)= \{x \in [0,1]: \exists f\in H, f(x) \ne x \} =\bigcup_{f\in H}\Supp(f)$.
\end{defi}

Thus the support of $f \in F$ is a finite union of open intervals;
observe that the isolated points of $\Fix(f)$ are rational possibly non dyadic.
Note that $\Supp(H)$ can be any union of open intervals.

\begin{defi}\label{defi-irreducible}
Let $H$ be a subgroup of $F$ and let $J$ be a non-empty $H$-invariant open interval.\\
The action of $H$ on $J$ is \emph{irreducible} if $J$ contains no point of $\Fix(H)$; in this case, $J$ is called an \emph{irreducible component} for $H$.\\
The action of $H$ on $J$  is called \emph{dyadically irreducible} if $J$ contains no point of $\Fix(H)\cap  \Z[\frac{1}{2}]$; if moreover the end-points of $J$ are dyadic then $J$ is called a \emph{dyadically irreducible component}.
\end{defi}
The support of $H$ decomposes as the disjoint union of its irreducible components. 
Note that the $H$-action on $J$ being dyadically irreducible is a weaker assumption than being irreducible, since $H$ might have some rational non-dyadic isolated fixed points in $J$ (see \cite{GS2017-SPb} for more on stabilizers of sets of rational non-dyadic points).

We now describe some of the subgroups of $F$, see \cite{Bbook,CFP1996} for details.

For an element $g$ of $F$, let the slope at $0$ (i.e. the slope of the affine piece with the left endpoint $0$) be given by $2^{\varphi_0(g)}$, and the slope at $1$ be given by $2^{\varphi_1(g)}$. This defines a group homomorphism
  \begin{align*}
      \varphi = (\varphi_0,\varphi_1): F \to \Z^2,
  \end{align*}
which is clearly surjective, thus inducing a surjective homomorphism $F/[F,F]\to\Z^2$. The latter is known to be an isomorphism:

\begin{theo}\cite[Theorem 4.1]{CFP1996}\label{theo-commutator}
    The commutator subgroup of $F$ consists of all elements in $F$ which are trivial on neighborhoods of $0$ and $1$. Furthermore, $F/[F,F] \cong \Z^2$.
\end{theo}

\begin{theo}\cite[Theorem 4.5]{CFP1996}
    The commutator subgroup $F'=[F,F]$ of the Thompson's group $F$ is simple.
\end{theo}

Another useful property of $F$ is its $n$-\emph{homogeneity}, as in the following theorem.
\begin{theo}\cite[Lemma 4.2]{CFP1996}, \cite[Theorem 3.2.3]{Bbook}.\label{theo-transitive}
Let $H$ be either $F$ or  its commutator subgroup $F'$.
    Let $0=x_0 < x_1 < \cdots < x_{n-1}< x_n = 1$ and $0=y_0 < y_1 < \cdots < y_{n-1}< y_n = 1$ be dyadic numbers in the interval $[0,1]$. Then there exists a map $f \in H$ such that $f(x_i) = y_i$ for all $i = 0,1,\ldots,n$. 
    If $x_{i-1} = y_{i-1}$ and $x_i = y_i$ for some $0< i \leq n$, then $f$ can be chosen trivial on the interval $[x_{i-1},x_i]$. 
\end{theo}

\begin{coro}\label{top-n-transitive}
For every $n\ge 1$, the action of $F$ on the set of strictly ordered $n$-tuples in $(0,1)$ has dense orbits.
\end{coro}

\begin{proof}
    Let $S = \{ z_0 =0 < z_1 < \cdots < z_n < z_{n+1} = 1 \}$ be a set of $n+2$ points in $[0,1]$. Let $T = \{ t_0 =0 < t_1 < \cdots < t_n < t_{n+1} = 1 \}$ be another set of $n+2$ points, and let $\epsilon >0$. 
    Let $\delta:=\frac14 \min\{|z_{i+1}-z_i|, |t_{i+1}-t_i| \textrm{ for } i=0, 1, \cdots n\}$.
    For each $1 \leq i \leq n$ choose dyadic points $x_i^-, x_i^+, y_i^-, y_i^+$ so that $x_i^-<z_i < x_i^+$ and $y_i^-<t_i<y_i^+$, and such that
    $|x_i^--x_i^+|< \delta$
  and  
    $|y_i^--y_i^+|< \min\{\epsilon,\delta\}$. Set $x_0^+ = y_0^+ = 0$, $x_{n+1}^- = y_{n+1}^- = 1$.
    In particular,     $0=x_0^+<x_1^-<z_1<x_1^+<x_2^-<z_2<x_2^+<\cdots$ and similarly
$0=y_0^+<y_1^-<t_1<y_1^+<y_2^-<t_2<y_2^+<\cdots$.
Then define $h \in F$ so that, for each $0 \leq i \leq n$, it maps $[x_i^-,x_i^+]$ linearly onto $[y_i^-,y_i^+]$ and $[x_i^+, x_{i+1}^-]$ linearly onto $[y_i^+,y_{i+1}^-]$. Then $h(z_i)\in [y_i^-, y_i^+]$ is in the $\epsilon$-neigbhorhood of $t_i$, for $1 \leq i \leq n$.
\end{proof}

Let $a < b \in [0,1]$ be dyadic points. Then the subgroup 
 \begin{align}\label{eq-restriction}F[a,b] \coloneqq  \{f \in F: \Supp(f) \subset [a,b]\}\end{align}
is isomorphic to $F$. Indeed, this is straightforward when $(a,b)=(1/4,3/4)$ (conjugate by the affine map $x\mapsto \frac{x}2+\frac14$) and the general case follows from 2-homogeneity.

\subsection{The space of subgroups and the Cantor--Bendixson rank}\label{subgroups-cb}
Let $G$ be a countable discrete group, and let  $\Sub(G)$ be the set of all subgroups of $G$ with the compact Hausforff topology described in the introduction. The group $G$ acts on $\Sub(G)$ continuously by conjugation.

We collect below some notation and basic facts. See \cite[Sections 2 and 3]{AG2025} for more discussions and properties concerning the topology on $\Sub(G)$ and its Cantor--Bendixson theory.

If $H\in\Sub(G)$, define $\Subb{G}{H}$ 
as the set of subgroups of $G$ containing $H$. It is always closed in $\Sub(G)$, and it is open if and only if $H$ is finitely generated.

Let $X$ be a Hausdorff topological space. Define the \emph{perfect kernel} $\PK(X)$ of $X$ as the union of all subsets $Y$ of $X$ such that $Y$ has no isolated point (of $Y$). This is a closed subset of $X$ with no isolated point (i.e., $\PK(X)$ is perfect). Its complement $X\smallsetminus\PK(X)$ is called the \emph{scattered part} of $X$.

The \emph{derived subset} $X'$ of $X$ is the complement in $X$ of the (open) set of isolated points of $X$.
 We set $X^{(0)} = X$, and define using transfinite recursion the \emph{Cantor--Bendixson derivatives} $X^{(\alpha)} = (
X^{(\alpha-1)})'$ when $\alpha$ is a successor, and $X^{(\alpha)} = \bigcap_{\beta < \alpha} X^{(\beta)}$ if $\alpha$ is a limit ordinal. 
There exists an ordinal $\alpha$ such that $X^{(\alpha)} = X^{(\alpha+1)}$, and the least such $\alpha$ is called the \emph{Cantor--Bendixson rank} of $X$, which we denote by $\Rk_{\mathrm{CB}}(X)$. Then $ \PK(X)=X^{(\alpha)}$.

On the scattered part $X\smallsetminus\PK(X)$, one can quantify how `deep' a given point sits in $X$. Namely, the \emph{isolation Cantor-Bendixson rank} of a point $x$ of the scattered part is the unique ordinal $\alpha$ such that $x$ is isolated in $X^{(\alpha)}$, i.e. the smallest $\alpha$ such that $x\in X^{(\alpha)}\smallsetminus  X^{(\alpha+1)}$.

In particular, isolated points have rank $0$. 
Note that \cite{AG2025} uses a distinct convention, defining ``the erasing Cantor-Bendixson rank" $\rk^{\times}_{\CB}(x,X)$ as $\alpha+1$ rather than $\alpha$. Recalling that each ordinal is by definition the set of its predecessors, we always have $\Rk_{\mathrm{CB}}(X)=\{\rk_{\CB}(x,X):x\in X\smallsetminus \PK(X)\}$.

If $X$ is a Polish space, by the Cantor--Bendixson theorem, the open complement $C$ of $\PK(X)$ is countable, and $\Rk_{\mathrm{CB}}(X)$ is a countable ordinal. Moreover, in this case, a point $x\in X$ belongs to  $\PK(X)$ if and only if $x$ is a \emph{condensation point}, i.e. every neighborhood of $x$ is uncountable. Hence, if $X$ is a compact totally disconnected metrizable space, either $X$ is countable and then $\PK(X)$ is empty, or $X$ is uncountable and $\PK(X)$ is homeomorphic to a Cantor space.

For a group $G$ (supposed discrete here), it is natural to study $\Sub(G)$ under this perspective.
The perfect kernel $\PK(\Sub(G))$ is denoted $\PK(G)$ and is called the \emph{perfect kernel} of $G$.
The Cantor--Bendixson rank $\Rk_{\mathrm{CB}}(\Sub(G))$ is denoted $\Rk_{\mathrm{CB}}(G)$ and is called the \emph{Cantor--Bendixson rank of $G$}. We define accordingly $\rk_{\CB}(H,G)=\rk_{\CB}(H,\Sub G)$ and call it the \emph{isolation Cantor--Bendixson rank of $H$ in $G$}. 

If $G$ is countable, $\Sub(G)$ is compact metrizable, and hence the previous facts apply: $\Rk_{\mathrm{CB}}(G)$ is countable, $\PK(G)$ has a countable complement and is either empty or homeomorphic to a Cantor space.

\section{Proof of Theorem \ref{theo-11}}\label{proof-theo11}

For a finite subset $Y$ of $\Z[1/2]\cap (0,1)$, let $F_Y\subset F$ be its stabilizer. Then it coincides with its pointwise stabilizer, since $F$ is order-preserving on $[0,1]$. 
Note that $F_Y$ is isomorphic to the direct product $F^n: = F \times \cdots \times F$, where $n=|Y|+1$.

The abelianization of $F_Y$ is thus given by the homomorphism $\varphi_Y:F_Y\to\Z^{2n}$ whose components are given by the 2-logarithm of the slope at $0$, of the slope at $1$, and of the left and right slopes at all points of $Y$ (i.e.\ the slope of the affine piece with the left (respectively right) endpoint $y\in Y$). 
Its kernel is the commutator subgroup $F'_Y=[F_Y,F_Y]$.

The following simple lemma is a particular case of the computation of the Bieri--Neumann--Strebel invariant in $F$ (\cite[Theorem B1]{BNS} combined with the computation in \cite[\S 8]{BNS}.)

\begin{lemma}\label{lemma-finite-generated1}
A subgroup $K \subseteq F$ satisfying $F'\subseteq K$ is finitely generated if and only if it is neither contained in $\Ker\varphi_0$ nor in $\Ker\varphi_1$.
\end{lemma}

\begin{proof}
If $K$ is a finitely generated subgroup of $\Ker \varphi_0$ (respectively of $\Ker \varphi_1$), then there is $a\in (0,1)$ 
such that the support of any $f\in K$ does not intersect $[0,a]$ (respectively $[a,1]$). This is not compatible with $K$ containing $F'$. 

Suppose that 
$K$ is contained neither in $\Ker\varphi_0$ nor in $\Ker\varphi_1$.
 If $K$ has finite index in $F$, then it is finitely generated; otherwise, $K/F'$ is cyclic, thus $K= \langle F',h\rangle$ for some $h \in F$. From the assumption, the slope of $h$ at $0$ and $1$ are both non-trivial.

We claim that there exists a segment $J \subset (0,1)$ such that $K= \langle F[J], h \rangle$. Granted the claim, finite generation follows since $F[J]\simeq F$ is finitely generated.

    Thus, let us prove the claim. 
    Choose $J$ large enough so that $J$ is properly contained in the union $h^{-1}(J) \cup J \cup h(J)$. For instance, $J$ containing all the breakpoints of $h$ in its interior has this property. Note that 
     $$ h^{-1}F[J]h \cup F[J] \cup hF[J]h^{-1} = F[h^{-1}(J) \cup J \cup h(J)] \subset F'.$$ 
    
   Then for $\ell \geq 2$ we have a proper inclusion $h^{-(\ell-1)}(J) \cup J \cup h^{\ell-1}(J) \subset h^{-\ell}(J) \cup J \cup h^\ell(J)$. This implies that
      $$\bigcup_{\ell \geq 1} h^{-\ell}(J) \cup J \cup h^\ell(J) = (0,1),$$
   and so 
     $$\bigcup_{\ell \geq 1} F[h^{-\ell}(J) \cup J \cup h^\ell(J)] = F'$$
   and $K \subseteq \langle F[J],h \rangle$; the other inclusion is immediate since $F[J]\subset F'$. 
 \end{proof}

 \begin{lemma}\label{lemma-finite-generated}
Let $Y$ be a finite subset of $\Z[1/2]\cap (0,1)$ of cardinal $n-1$. For a subgroup $K \subset F_Y$ satisfying $F'_Y\subset K$, the subgroup $K$ is finitely generated if and only if $K$ is not contained in the kernel of any of the $2n$ slope homomorphisms (right at $0$, left at $1$, left and right at elements of $Y$).
\end{lemma}
\begin{proof}

The set $Y$ divides $(0,1)$ into $n$ open intervals with endpoints in $\{0,1\} \cup Y$, which are thus naturally ordered from left to right. The restriction \eqref{eq-restriction} of $F$ to the closure of each of these intervals is a subgroup $F_i$ isomorphic to $F$, and the subgroup
$F_Y$ is the direct product of all Thompson groups $F_i$, $i=1,\ldots,n$. We denote by $F_i'$ the commutator subgroup of $F_i$, $i = 1,\ldots,n$. 

Assume $K$ is not contained in the kernel of any of the $2n$ slope homomorphisms $\varphi_{\epsilon,i}$, $\epsilon \in \{0,1\}$, $1\leq i \leq n$.
Each projection $K_i$ of $K$ into one of the $F_i$ contains $F'_i$ and is finitely generated by Lemma~\ref{lemma-finite-generated1} by, say, a set $S_i$. Lifting each of the $S_i$ and taking their union, we obtain a finite set $S$. Let $T$ be a finite subset of $F_Y'$ consisting of one non-trivial element in each $F'_i$. Let $\Lambda\le K$ be a subgroup (finitely) generated by $T\cup S$.

Observe that $\Lambda$ projects onto each $K_i$ (thus its image contains $F_i'$)
and meets each $F_i'$ non-trivially.
Since $\Lambda\cap F'_i$ is easily seen to be normal in $\Lambda\cap F_Y'$, where $F_Y'=\prod_{i = 1,\ldots,n} F'_i$, its projection 
$\Lambda\cap F'_i= \mathrm{pr}_{F_i'}(\Lambda\cap F'_i)$ is normal in the simple group $F'_i=\mathrm{pr}_{F_i'}(\Lambda\cap F_Y')$.
Since  $\Lambda\cap F'_i$ is non-trivial, it is equal to $F'_i$. So $\Lambda$ contains $F'_Y$.

Thus $F_Y\ge K\ge \Lambda\ge F'_Y$, hence $\Lambda$ (containing the derived subgroup) is normal in $K$, and $K/\Lambda$, as a subquotient of $F_Y/F'_Y$, is finitely generated (abelian), and hence $K$ is finitely generated.
\end{proof}

For a subgroup $K \leq F_Y \leq F$, we next consider the inclusion $\Subb{F_Y}{K} \to \Subb{F}{K}$. 

\begin{lemma}\label{overgroups}
Let $Y$ be a finite subset of $\Z[1/2]\cap (0,1)$. Let $H$ be a subgroup of $F$ containing $F'_Y$. Let $Z$ be the set of global fixed points of $H$ in $(0,1)$ (so $Z\subset Y$). Then $H\ge F'_Z$.
\end{lemma}
\begin{proof}

Write $Y=\{x_1,\dots,x_{n-1}\}$ with $0=x_0<x_1<\dots<x_{n-1}<x_n=1$. Consider $g\in F_Z'$. Without loss of generality we can assume that $\Supp (g) \subset (x_i,x_j)$ for some $0 \leq i,j\leq n$, where $x_i,x_j \in Z$ and for $i < k<j$ we have $x_k \notin Z$.  Let $y<x_j$ be greater than $\sup(\Supp (g))$. The infimum of the smallest interval containing the orbit $Hy$ is $<x_j$ and is fixed by $H$. Then by the assumption on $H$ it equals $x_i$. So there exists $h\in H$ such that $hy<x_{i+1}$. So $hgh^{-1}$ is supported by some open interval whose closure is contained in $(x_i,x_{i+1})$, hence $hgh^{-1}\in F'_Y$, and $F'_Y\le H$. Thus $g\in H$. It follows that $F_Z' \leq H$.

\end{proof}

\begin{lemma}\label{lemma-convergence}
Let $Y$ be a finite subset of $\Z[1/2]\cap (0,1)$.
For every $K\in\Subb{F_Y}{F'_Y}$, the closed subset $\Subb{F_Y}{K}$ is open in 
$\Subb{F}{K}$.
\end{lemma}

\begin{proof}
Otherwise, there exists $H\in\Subb{F_Y}{K}$ and a sequence $(H_j)_{j\ge 0}$ in   $\Subb{F}{K}\smallsetminus\Subb{F_Y}{K}$ converging to $H$.

Let $Z_j$ be the fixed-point-set of $H_j$ in $(0,1)$. It is contained in $Y$, so ranges over finitely many subsets. Hence, up to extracting a subsequence, let us suppose $Z_j$ equals $Z$ for some given subset $Z$ of $Y$. By the assumption that $H_j\notin\Subb{F_Y}{K}$, $Z$ is a proper subset of $Y$.

By Lemma \ref{overgroups}, $H_j\ge F'_Z$ for all $j$, and hence by convergence, $H\ge F'_Z$, a contradiction since $H\le F_Y$ fixes every point in $Y$.
\end{proof}

\begin{prop}\label{cbrank-fix}
Let $Y$ be a finite subset of $\Z[1/2]\cap (0,1)$ of cardinal $n-1\ge 0$.
Let $K\in\Subb{F_Y}{F'_Y}$ be finitely generated. Then $\rk_{\CB}(K,F) $ is finite and equals  the $\mathbf{Q}$-rank of the finitely generated abelian group $F_Y/K$.
The latter achieves all values in $\{0,\dots,2n-1\}$ when $K$ ranges over such subgroups.
\end{prop}
\begin{proof}
The abelianization $F_Y/F'_Y$ of $F_Y$ is isomorphic to $\Z^{2n}$, via the $2n$ slopes at $Y\cup \{0,1\}$.
By Lemma \ref{lemma-finite-generated}, $K\supset F'_Y$ is finitely generated if and only if it contains an element, say $f$, of $F_Y$ with all $2n$ slopes nontrivial, thus excluding $K=F'_Y$ i.e., the rank $2n$ in the quotient.
Conversely, since such an $f$ exists, we can achieve all other ranks, by pulling-back an increasing union of subgroups of $\Z^{2n}$ 
starting from the cyclic subgroup $\langle F_Y',f \rangle/F_Y'$.

The inclusions $\Subb{F_Y}{K}\subset \Subb{F}{K}\subset \Sub(F)$  are  clopen embeddings, successively by Lemma \ref{lemma-convergence} and since $K$ is finitely generated, hence the equality of the 
isolation Cantor--Bendixson ranks 
$r:=\rk_{\CB}(K,F)= \rk_{\CB}(K,F_Y)$.
The canonical map $\Subb{F_Y}{K}\to \Sub(F_Y/K)$ is a homeomorphism which maps $K$ to $\{0\}$, hence $r$
equals the Cantor--Bendixson rank of $\{0\}$ in $\Sub(F_Y/K)$, which is indeed equal to the $\mathbf{Q}$-rank of $F_Y/K$.
\end{proof}

To conclude the proof of Theorem \ref{theo-11}, the existence of subgroups of isolation Cantor--Bendixson rank $\ge n$ for each $n$ means $\Rk_{\CB}(F) \geq \omega$.

Here is a slight refinement:

\begin{prop}\label{limits-isolated}
The trivial subgroup $\{\id\}$ is a limit of a sequence of subgroups $(H_n)_{n \in \mathbf{N}}$ with $H_n$ having isolation Cantor--Bendixson rank $\rk_{\CB}(H_n,F)=2n-1$ in $\Sub(F)$. In particular, it is also a limit of isolated points.
\end{prop}
\begin{proof}

Choose a collection of $n$-element subsets $Y_n\subset \Z[1/2]\cap (0,1)$ so that $(Y_n)_{n \in \mathbf{N}}$ converges to $[0,1]$ in the Hausdorff topology. 
Choose $H_n\in\Subb{F_{Y_n}}{F'_{Y_n}}$ finitely generated with $H_n/F'_{Y_n}$ cyclic. Then $(H_n)_{n \in \mathbf{N}}$ converges to $\{\id\}$. Indeed, if $L$ is a limit point of $(H_n)_{n \in \mathbf{N}}$ and $g \in L$, then $g \in H_n$ for every large enough $n$, which implies that $g$ has a dense set of dyadic fixed points, and so $g = {\id}$.
\end{proof}

\begin{remark}
Following \cite[Definition 3.1]{C06}, a subgroup $H$ of a finitely generated group $G$ is \emph{almost maximal} in $G$ if the number of subgroups of $G$ containing it is finite. Thus, any finitely generated almost maximal subgroup $H$ is isolated in $\Sub G$.
It was proved in \cite[Theorem 4.1]{GS2017} (almost maximal subgroups are called of \emph{quasi-finite index} there) that in $\Sub(F)$, there exists a decreasing sequence of almost maximal subgroups whose intersection is reduced to $\{\id\}$.
Indeed, they observe that $F_Y$, as above, is almost maximal, and that, for an increasing sequence $(Y_n)$ with dense union, we have $\bigcap_{n \in \mathbf N}(F_{Y_n})=\{\id\}$.
\end{remark}

\begin{remark}
  The stabilizer of a single (not necessarily dyadic or rational) point of $(0,1)$ is a maximal subgroup of $F$ \cite{Savchuk2015}. The stabilizer of any dyadic point is a finitely generated maximal subgroup of $F$ and so it isolated in $\Sub(F)$ and in the subspace $\mathcal M$ of maximal subgroups in $\Sub{F}$, showing that the Cantor-Bendixson rank of $\mathcal M$ is at least $1$.  The space of stabilizers of singletons is properly contained in the subspace of maximal subgroups of $F$ in $\Sub(F)$, as there exist maximal subgroups of infinite index in $F$ which do not fix any point in $[0,1]$ \cite{GS2017}. The action of $F$ on the Cantor set $\Omega = \{0,1\}^{\mathbf N}$ of the binary expansions of numbers in $[0,1]$, and the induced action of $F$ by conjugation on $\Sub(F)$ was studied in \cite{Savchuk2015}, where it was shown that the closure of the orbit of dyadic points in $\Sub(F)$ has Cantor-Bendixson rank $1$, and properly contains the set of stabilizers of irrational points in the perfect kernel. 
\end{remark}

\section{Proof of Theorem \ref{theo-12}}\label{proof-theo12}

For definitions of a dyadically irreducible action of a subgroup $A < F$, and of (dyadically-)irreducible components, see Definition \ref{defi-irreducible}.

\begin{lemma}
\label{lemma-cyclic}
Let $A$ be a subgroup of $F$ and let $J$ be an open $A$-invariant interval on which $A$ acts dyadically irreducibly. Let $L$ be a subgroup of $F$ centralizing $A$ and leaving $J$ invariant.
Then the restriction of $L$ to $J$ (i.e., the image $L[J]$ of $L$ in $F[J]$) is cyclic.
\end{lemma}

\begin{proof}[Proof of Lemma~\ref{lemma-cyclic}]
Let $J = (a_-,a_+)$. We claim that $L[J]$ acts freely on $J\cap\Z[1/2]$. 

Indeed, consider $g \in L$, with $g|_J\neq\id_J$. So $\Supp(g)\cap J\cap\Z[1/2]$ is a nonempty finite disjoint union of intervals of $\Z[1/2]$, whose endpoints in $J$ are dyadic (recall that the end-points of $J$ are not necessarily dyadic). 
By commutation these finitely many intervals are permuted by $A$, and thus by order-preservation they are individually $A$-invariant.
By dyadical irreducibility,  $A$ does not fix any dyadic point of $J$, so $\Supp(g)\cap J\cap\Z[1/2]=J\cap\Z[1/2]$, thus proving the claim.

Now let $\phi:L[J]\to\{2^n:n\in\Z\}$ be the homomorphism mapping $g$ to its right slope at $a_-$. 
Any element $g\in \Ker \phi$ fixes every point in an open subinterval of $J$, and by the Claim $g=\id$. Thus $\phi$ is injective and $L[J]$ is cyclic.
\end{proof}

\begin{lemma}
\label{lem: support of abelian}
\label{lem: abelian + finite fixed-pt -> fg}
Let $A$ be an abelian subgroup of $F$. 
For each dyadically irreducible component $I$ of $A$, the restriction $A|I$ is infinite cyclic, 
$I$ decomposes into finitely many irreducible components, and on each of them the restriction of $A$ is infinite cyclic and acts freely.
If $\Fix(A)$ is finite, then $A$ is finitely generated.
\end{lemma}

\begin{proof}[Proof of Lemma~\ref{lem: support of abelian}]

The open set $\Supp(A)$ decomposes as the disjoint union $\{J_n\}$ of its irreducible components.
By merging some of them when they are separated by an isolated non dyadic fixed point of $A$, we get the decomposition into dyadically irreducible components $\{I_k\}$.
Then applying Lemma~\ref{lemma-cyclic} to $L=A$, we obtain that each restriction $A|{I_k}$ is cyclic, generated by say $m_k$. It follows that there is at most a finite number of non-dyadic fixed points in $I_k$. Since $m_k$ fixes all of $\Fix(A|I_k)$, it fixes the isolated non dyadic fixed points of $A$ contained in $I_k$. Thus, $m_k$  further restricts to each irreducible components $J$ contained in $I_k$ in a cyclic subgroup without global fixed point, and thus acting freely.
If $\Fix(A)$ is finite, so is the number of dyadically irreducible components, and thus $A$ is a subgroup of the group $\overline A$ 
finitely generated by the extension $\overline{m_k}$ of $m_k$ by the identity outside $I_k$.
Thus $A$ is finitely generated.
\end{proof}

We now prove Theorem \ref{theo-12}. Let $G$ be a subgroup of $F$. Say that a subset $Y$ of $[0,1]$ is $G$-\emph{cleaving} if for every $g\in G$, either $g$ is identity on $Y$, or $gY\cap Y=\emptyset$. So every subset of a cleaving subset is cleaving. We say that $G$ is \emph{cleaving} if there is a nonempty open $G$-cleaving subset, which can be chosen to be a dyadic interval.

\begin{prop}
\label{prop: abelian -> cleaving}
If $G \leq F$ is cleaving then $G$ is a condensation point, and so it belongs to the perfect kernel $\PK(F)$.
\end{prop}

\begin{proof} Let $S$ be a dyadic interval included in a cleaving subset, and $M=F[S]$. Let $H$ be the stabilizer of $S$ in $G$. So there is a copy of the permutational wreath product $M^{(G/H)}\wr G$ in $F$, where the subgroup $G$ corresponds to itself. Since every neighborhood $\mathcal{V}$ of $\{1\}$ in $\Sub(M)$ is uncountable, we see that every neighborhood of $G$ contains $\{L^{(G/H)}\wr G:L\in \mathcal{V}\}$ for some $\mathcal{V}$ and hence every neighborhood of $G$ is uncountable.
\end{proof}

\begin{prop} Every abelian subgroup $A$ of $F$ is cleaving, and so $A \in \PK(F)$. 
\end{prop}

\begin{proof} Trivial if $A=\{\id\}$. Let $g$ be a nontrivial element of $A$. The support of $g$ is a finite disjoint union of open intervals, which are therefore $A$-invariant. Let $J$ be one of these intervals. The restriction $B$ of $A$ in $F[J]$ is abelian and $J$ is an irreducible component of $B$, 
hence by Lemma~\ref{lem: abelian + finite fixed-pt -> fg}
it is infinite cyclic, and hence virtually contains the image of $\langle g\rangle$. So $B=\langle b\rangle$ is infinite cyclic. Let $K$ be a nonempty open interval in $J$ such that $K\cap bK=\emptyset$. Then $K$ is $A$-cleaving.
\end{proof}

\section{Proof of Theorem \ref{theo-13}}\label{proof-theo13}

We now consider the subspace $\mathcal A \subset \Sub(F)$ of abelian subgroups of $F$, and the subset $\mathcal B$ of $\mathcal A$ of abelian subgroups of $F$ with finitely many global fixed points:
$$\mathcal B\coloneq \{A\in \mathcal A\mid \Fix(A) \text{ is finite}\}.$$
 By Lemma~\ref{lem: abelian + finite fixed-pt -> fg}, groups in $\mathcal B$ are finitely generated.

\begin{lemma}\label{lem: H f.g. abelian w. fin. many fixed points}
Let $A \in \mathcal B$ and let $p$ be its rank (i.e.\ $A\simeq \Z^p$).
Let $n$ be its number of dyadically irreducible components. Then $n\geq p$ and the centralizer $\mathcal C_F(A)$ of $A$ in $F$ is a finitely generated abelian subgroup of $F$, isomorphic to $\Z^n$.
\end{lemma}

Centralizers of (not necessarily abelian) subgroups of $F$ were first studied in \cite[Section 15]{GS1997}, as a part of the study of a more general class of groups defined by diagrams. There such a centralizer $C$ was shown to be isomorphic to the direct product of subgroups $C_i$, where $C_i$ corresponds to a restriction of $C$ to the suitable dyadic subinterval of $[0,1]$, and each $C_i$ is either trivial, or infinite cyclic or isomorphic to $F$. The same statement was proved by different methods in \cite[Theorem 1.2]{KM2012}, also in a more general context of groups of piecewise linear homeomorphisms of $[0,1]$ with finite number of (not necessarily dyadic) points. We give a direct proof of Lemma \ref{lem: H f.g. abelian w. fin. many fixed points} for completeness.

\begin{proof}
Since $\Fix(A)$ is finite, 
    the complement of its finite set of dyadic fixed points is a union of dyadically irreducible components $J_A = \{J_1,\ldots,J_{n}\}$.
   
   In fact, each restriction $A|_{J_i} = \{a|_{J_i}: a \in A\} $ is a cyclic group $\langle h_i\rangle\subseteq F[J_i]$ (Lemma \ref{lemma-cyclic}) acting dyadically irreducibly on $J_i$.
   Lemma \ref{lemma-cyclic} ensures that the centralizer of $\langle h_i\rangle$ in $F[J_i]$ is cyclic, say $\langle m_i\rangle$. 
   Let $\overline{m_i}\in F$ be the extension of $m_i$ by the identity outside of $J_i$.
   Then it follows that the centralizer of $A$ is the free abelian subgroup freely generated by the $(\overline{ m_i})_{i=1, \cdots,n }$. 
   Since it contains $A$, we get $n\geq p$.
\end{proof}

\begin{lemma}\label{lem:npcb}
Under the same assumptions as in Lemma~\ref{lem: H f.g. abelian w. fin. many fixed points}, $A$ is an isolated point in the $(n-p)$-th Cantor--Bendixson derivative $\mathcal A^{(n-p)}$. The subset $\mathcal{B}$ is an open subset of $\mathcal A$.
\end{lemma}
\begin{proof}
Since $A$ is finitely generated, 
the space $U_A\coloneq \Subb{F}{A}\cap \mathcal A$ of abelian subgroups that contain $A$ is a clopen neighborhood of $A$ in $\mathcal A$. By Lemma~\ref{lem: H f.g. abelian w. fin. many fixed points}, it coincides with the set of subgroups of the centralizer $\mathcal C_F(A)\simeq \Z^n$ that contain $A$.
This space is naturally homeomorphic to the space of subgroups of $\mathcal C_F(A)/A$, and this homeomorphism maps $A$ to $\{0\}$ (see for instance \cite[Proposition 3.5]{AG2025}). 
In particular, the Cantor--Bendixson rank of $A$ in $\mathcal{A}$ equals $n-p$, the rank of $\mathcal C_F(A)/A$.

For $A\in\mathcal{B}$, the clopen neighbourhood $U_A=\Subb{F}{A}\cap \mathcal A$ of $A$ consists of subgroups $B$ such that $A\subset B$ so $\Fix(B)\subset \Fix(A)$ is finite.
Thus $U_A\subset \mathcal B$ and $\mathcal{B}$ is open in $\mathcal A$.

\end{proof}

We now show that $\mathcal A \smallsetminus \mathcal B$ coincides with the perfect kernel $\PK_\mathcal A$ of $\mathcal A$, and that $\mathcal B$ is dense in $\mathcal A$. It is convenient to first prove the following auxiliary lemma.

\begin{lemma}\label{lemma-uncountable}
    $\mathcal A$ is uncountable.    
\end{lemma}

\begin{proof}

Consider pairwise disjoint nonempty open intervals $I_n$. Choose $1\neq f_n$ supported in $I_n$. Then the collection $(f_n)_{n\in \mathbf{N}}$ generates a copy of the free abelian group $\oplus_{\mathbf N} \Z$. 
The latter has continuum many subgroups, e.g., $\oplus_{P} \Z$ for $P$ ranging over subsets of $\mathbf{N}$.
\end{proof}

Let us show that the complement of $\mathcal B$ in $\mathcal {A}$ is Cantor set, i.e., that every $A\in\mathcal{A}\smallsetminus\mathcal{B}$ is a condensation point, 
i.e. that any of neighborhood of $A$ in $\mathcal{A}$ is uncountable.

For finite subsets $I,O$ of $F$, write 
$$U(I,O) = \{H \in \Sub(G): I \subset H \textrm{ and }O\cap H = \emptyset\}.$$
These form a basis of the topology of $\Sub(G)$.

Observe that if $A\in \mathcal A\smallsetminus \mathcal B$, then each of its subgroups has an infinite fixed-point set, since containing $\Fix(A)$, and so belongs to $\mathcal A\smallsetminus \mathcal B$. Thus, finitely generated subgroups are dense in $\mathcal A\smallsetminus \mathcal B$; it is enough to show that they are condensation points.

Let $A\in \mathcal A\smallsetminus \mathcal B$ be finitely generated. 
Its support $\Supp(A)$ is a finite union of open intervals: the union of the supports of its generators.
Since its complement $\Fix(A)$ is infinite by definition, it must contain an open interval $J$.
Choose in $J$ an infinite sequence of non-empty open intervals $J_n$ which are pairwise disjoint. The set $\mathcal{A}[J_n]$ of abelian subgroups of $F$ with support contained in $J_n$ is uncountable by Lemma \ref{lemma-uncountable}. 
If $U(I,O)\cap \mathcal A$ is a basic neighborhood of $A$ in $\mathcal A$ (in particular $I\subset A$), then there exists $n$ such that for every $B\in\mathcal{A}[J_n]$ we have $(A\oplus B)\cap O=\emptyset$ (it is enough to choose $n$ such that for each $f$ in the finite set $O$, the intersection 
$\Supp(f)\cap \Fix(A)$ is not contained in $J_n$); in particular 
$A\oplus B\in U(I,O)\cap \mathcal A$. So every neighborhood of $A$ is uncountable.

We now check that $\mathcal B$ is dense in $\mathcal A$. 

Let $A \notin \mathcal B$ and let $U(I,O)\cap \mathcal A$ be an open neighborhood of $A$ in $\mathcal A$. 
Then the support  $\Supp(H_I)$ of $H_I\coloneq \langle h \in I\rangle$ is a finite collection of open intervals, and its complement $\Fix(H_I) = [0,1] \smallsetminus \bigcup_{h \in I} \Supp (h)$ consists of some isolated points and a finite collection of closed intervals $L_1,\ldots,L_m$ with dyadic endpoints.
For each such interval $L_j$ choose $g_j \notin O$ with $\Supp (g_j) = L_j$. Then the subgroup of $F$ generated by $H_I$ and $g_1,\ldots,g_m$ belongs to $\mathcal B \cap U(I,O)$.

This concludes the proof of Theorem~\ref{theo-13}.

\section{On the dynamics on the subspace of abelian groups}\label{dynamics}

For $H \in \Sub(F)$ and $f \in F$ we denote by $f\cdot H: = f H f^{-1}$ the conjugate of $H$ by $f$.

\begin{prop}\label{accumulation}
The $F$-orbit under conjugation of $H\in \Sub(F)$ accumulates to $\{\id\}$ for any $H$ such that 
either $\Fix (H)$ is infinite, or $H$ is abelian.
\end{prop}

\begin{lemma}\label{power-commute}
Let $c,f\in F$ and $k,n,m$ be non zero integers with $c\neq \id$ and $f^kc^nf^{-k}=c^m$. Then $n=m$ and $cf=fc$.
\end{lemma}
\begin{proof}
Let $x=x(c) \geq 0$ be the supremum of the connected component $C$ of $0$ in $\Fix (c)$. Since $x(c)=x(c^n)=x(c^m)$, 
we see that $x$ is fixed by $f$. So taking the right slope at $x$ is a homomorphism from $\langle f,c\rangle$ to an infinite cyclic group that is non-trivial on $c$ and hence $m=n$.

So, the assumption is now that $c^n$ and $f^k$ commute.

We first prove the conclusion $fc=cf$ in the case  $\Fix (c)\cap\Z[1/2]=\{0,1\}$.

By Lemma~\ref{lemma-cyclic}, the centralizer $\mathcal{C}_F(c^n)$ is cyclic for all nonzero $n$. In particular, $f^k$ and $c^n$ both belong to it and hence have a common nontrivial power, so in particular $\Fix(f)\cap\Z[1/2]=\{0,1\}$. 

The ascending union $Q(c)=\bigcup_\ell \mathcal{C}_F(c^{\ell !})$ is locally cyclic, hence abelian.
Since $Q(c)$ is abelian containing $c$, we have $Q(c)\subset \mathcal{C}_F(c)$. Since by definition the other inclusion holds, we deduce $Q(c)=\mathcal{C}_F(c)$. In other words, $\mathcal{C}_F(c^\ell)=\mathcal{C}_F(c)$ for every $\ell\ge 1$.

Since $\Fix(f)\cap\Z[1/2]=\{0,1\}$, the same conclusion holds for $f$:  $\mathcal{C}_F(f^\ell)=\mathcal{C}_F(f)$ for every $\ell\ge 1$.

Hence since $c^n$ and $f^k$ commute, $f^k\in\mathcal{C}_F(c^n)=\mathcal{C}_F(c)$, so $c\in\mathcal{C}_F(f^k)=\mathcal{C}_F(f)$ and thus $c$ and $f$ commute.

Next, for $c$ arbitrary, write $Y=\Fix(c)$ and let $Y'$ be $Y$ minus the isolated non-dyadic points of $Y$. 
So $Y'$ is an $f$-invariant finite union of closed intervals (possibly singletons) with dyadic endpoints. The finite collection $Z$ of these endpoints is thus pointwise fixed by $f$ and $c$.
Let $J$ be any connected component of $[0,1]\smallsetminus Z$. Then $J$ is dyadic open interval, invariant under $c$ and $f$. Then two possibilities can occur.
\\
-- If $c$ is identity on $J$, then the conclusion that $c$ and $f$ commute on $J$ is trivial.
\\
-- If $c$ is not identity on $J$, then $J$ is a dyadically irreducible component for $\langle c\rangle$. Then the first case applies (since $J$ is a dyadic interval, and so $F[J]$ is isomorphic to $F$, and $\Fix (c|J)\cap\Z[1/2]=\{$\text{endpoints of }$J\}$) and we deduce that $c$ and $f$ commute on $J$.

Since $f$ and $c$ commute on all components of $[0,1]\smallsetminus Z$ and $Z\subset \Fix(c)\cap \Fix(f)$, we deduce that $f$ and $c$ commute.
\end{proof}

\begin{proof}[Proof of Proposition \ref{accumulation}]
Suppose $\Fix(H)$ is infinite, and choose a subset $S$ of $\Fix (H)$ of cardinal $2^n-1$. By Corollary \ref{top-n-transitive}, there exists $f_n\in F$ such that the subset $T_n\coloneq f_nS$,  is at Hausdorff distance less than $2^{-(n+2)}$ to the set  of dyadic points $\{k/2^n:0<k<2^n\}$. So $T_n\subseteq\Fix( f_n \cdot H)$.
We claim that $f_n\cdot H\to \{\id\}$ in the Chabauty topology. Indeed, if $G$ is a limit point of the sequence $(f_n\cdot H)_{n \in \mathbf N}$ and $g\in G$ then for $n$ large enough, $g\in f_n\cdot H$, so $g$ has a fixed point in each interval $[k-1/2^n,k+1/2^n]$. This holds for each $n$, so $g$ has a dense set of fixed points and $g=\id$ follows.

 The remaining case to consider is when $H$ is abelian with $\Fix(H)$ finite.
 
 This implies, by Lemma \ref{lem: abelian + finite fixed-pt -> fg}, that $H$ is finitely generated. We distinguish two cases to consider.

 Suppose $\Fix(H)\ne \{0,1\}$. Let  $\mathcal{J}_H=\{J_1,\ldots,J_{k}\}$ be the finite collection of irreducible components of $H$, ordered so that $\sup J_i=\inf J_{i+1}$, and let $J_H=\Supp(H)$ be its union.
 Pick any $f \in F$ with $f(\inf J_k)<\sup J_1$, with $\Fix(f )=\{0,1\}$.

We claim that ${f ^{n}}\cdot H\cap H=\{\id\}$ for every positive integer $n$. Granted the claim, it follows that ${f ^{n}}\cdot H\cap {f ^{m}}\cdot H=\{\id\}$ when $n\neq m$.
Thus $(f ^n\cdot H)_n$ tends to $\{\id\}$.

Let us prove the claim. Write $a=\sup J_1$, $b=\inf J_k$, $b'=f^n(b)$, so $0< b'<a\le 1$. Next observe that, by Lemma~\ref{lem: support of abelian}, every $h\in H$ is either identity or fixed-point-free on $J_1=(0,a)$, and similarly every $h\in f^n\cdot H$ is either identity of fixed-point-free on $f^n(J_k)=(b',1)$. Let $h\in f^n\cdot H\cap H$, so $h$ fixes $a$ and $b'$, so $h$ cannot be fixed-point-free on neither $(0,a)$ nor $(b',1)$, and hence it is identity on both intervals, whose union is $(0,1)$, so $h$ is identity.

Now we treat the case $\Fix(H)= \{0,1\}$. 
So, by Lemma \ref{lem: abelian + finite fixed-pt -> fg}, 
$H=\langle c\rangle$ is cyclic with a single irreducible component $J = (0,1)$.
Let $f\in F$.
If two different $f^m\cdot \langle c\rangle$ and $f^n\cdot \langle c\rangle$ have a non trivial intersection, then there exist nonzero $i,j,k$ such that $f^kc^jf^{-k}=c^i$ and Lemma \ref{power-commute} then implies $fc=cf$.
Thus, if we take $f$ outside of the centralizer of $c$, the $f^n\cdot H$ have pairwise trivial intersections when $n\in\mathbf{N}$, and  so the sequence $(f^n \cdot H )_{n\in \mathbf{N}}$ converges to $\{\id\}$.
\end{proof}

 \begin{remark}
  
   Recently, an AI-proof of the non-amenability of Thompson's group $F$ was announced, which is currently being checked by the mathematical community. If $F$ is non-amenable, then a stronger statement than that in Proposition \ref{accumulation} is true. Namely, in that case by \cite[Theorem 1.6]{LBMB2018} $F$ is $C^*$-simple. For a general group $G$, $C^*$-simplicity is equivalent to $\{\id\}$ being the only minimal closed invariant subset of the subspace of amenable subgroups of $\Sub(G)$, which includes the part of the statement in Proposition \ref{accumulation} for the abelian subgroups. 
    
 \end{remark}

\end{document}